\documentclass[11pt, reqno]{amsart}
\usepackage{amsfonts}
\usepackage{amsmath}
\usepackage{amssymb, color}
\usepackage{amscd}
\usepackage[mathscr]{eucal}
\usepackage{url}
\usepackage{enumerate}

\usepackage{tikz}
\usetikzlibrary{decorations.markings, arrows.meta}
\tikzset{
mid arrow/.style={postaction={decorate, decoration={
markings,
mark=at position 1.0 with {\arrow{Straight Barb}}
}}},
}
\allowdisplaybreaks[1]

\theoremstyle{plain}

\newtheorem{theorem}{Theorem}[section]

\newtheorem{cor}[theorem]{Corollary}
\theoremstyle{definition}

\numberwithin{equation}{section}

\makeatletter
\def\imod#1{\allowbreak\mkern5mu({\operator@font mod}\,\,#1)}
\makeatother

\makeatletter
\@namedef{subjclassname@2020}{%
  \textup{2020} Mathematics Subject Classification}
\makeatother

\begin{document}

\title[Ramsey number of the Petersen graph]{On the Ramsey number of the Petersen graph}

\author{Dermot M\lowercase{c}Carthy}

\address{Dermot M\lowercase{c}Carthy, Department of Mathematics \& Statistics, Texas Tech University, Lubbock, TX 79410-1042, USA}
\email{dermot.mccarthy@ttu.edu}
\urladdr{https://www.math.ttu.edu/~mccarthy/}


\begin{abstract}
We prove that the Ramsey number of the Petersen graph is at least $22$.
This improves on the previously best-known lower bound of $19$, due to Harborth and Krause from 2006.
To establish our lower bound, we prove that the Sachs graph of order $21$, which is self-complementary, does not contain a subgraph isomorphic to the Petersen graph.


\end{abstract}

\maketitle


\section{Introduction}\label{sec_Intro}
\begin{figure}[htbp]
    \centering
\begin{tikzpicture}[
    scale=1.25,
    vertex/.style={circle, draw=black, fill=blue!50, inner sep=0pt, minimum size=6pt},
    edge/.style={thick, black}
]

    \foreach \i in {1,...,5} {
        \node[vertex] (R\i) at ({90 + (\i-1)*72}:2) {};
    }
    
    \foreach \i in {1,...,5} {
        \node[vertex] (r\i) at ({90 + (\i-1)*72}:1) {};
    }

    \draw[edge] (R1) -- (R2) -- (R3) -- (R4) -- (R5) -- (R1);

    \draw[edge] (r1) -- (r3) -- (r5) -- (r2) -- (r4) -- (r1);

    \foreach \i in {1,...,5} {
        \draw[edge] (R\i) -- (r\i);
    }

\end{tikzpicture}
\caption{The Petersen Graph}
    \label{fig:petersen_graph}
\end{figure}
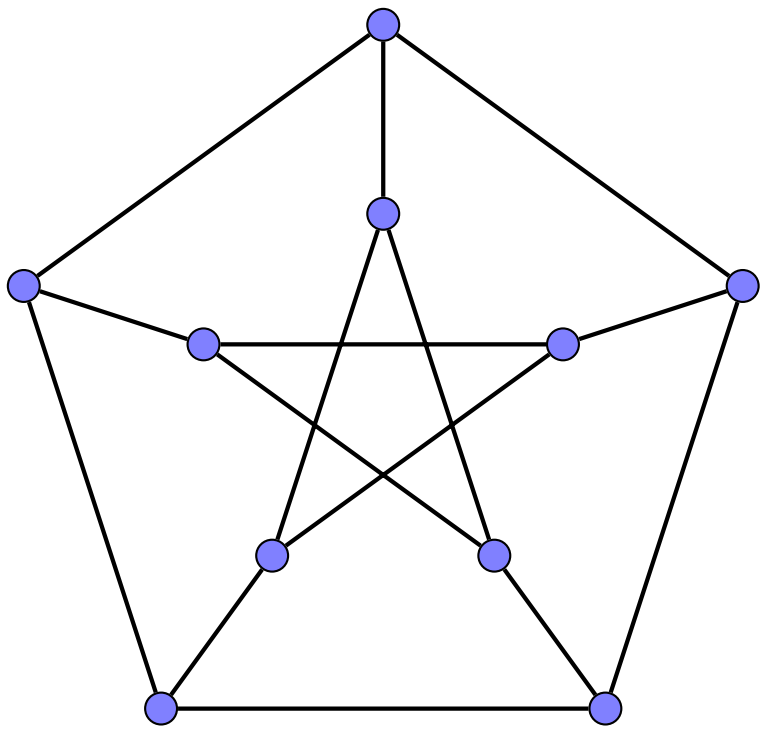

The Petersen graph is a well-known undirected graph with 10 vertices and 15 edges.
Figure \ref{fig:petersen_graph} shows its most common diagrammatical representation. 

To quote from the opening line of Chartrand and Wilson \cite{CW}, which outlines many significant properties of the Petersen graph, 
``It is remarkable how very often (this) one particular graph is encountered throughout graph theory''. 
Many noteworthy results involving the Petersen graph show it to be the only graph, or the smallest graph, to have a certain property.
For example, it is the only (3,5)-cage \cite{CW} and it is the smallest snark \cite{HS}. 
Indeed, in 1898, Petersen showed that it was the smallest 3-regular bridgeless graph with no 3-edge-coloring \cite{P}, resulting in the graph being given his name.
For a more comprehensive account of the Petersen graph's remarkable properties please see \cite{CHW, CM, CW, HS}.

Given its ubiquity, it is somewhat surprising that there hasn't been much investigation into the Ramsey number of the Petersen graph.
Recall, for graphs $G_1$ and $G_2$, the Ramsey number $R(G_1, G_2)$ is the least positive integer $n$ such that any 2-coloring of the edges of the complete graph with $n$ vertices is guaranteed to contain either a subgraph in color one isomorphic to $G_1$ or a subgraph in color two isomorphic to $G_2$. We write $R(G)$ for $R(G,G)$ and call it the Ramsey number of $G$.
In 2006, Harborth and Krause proved that the Ramsey number of the Petersen graph, $P$, is at least $19$, i.e., $R(P) \geq 19$, by using a computer search to find distance colorings  \cite{HK}.
This is the current best-known lower bound for the Ramsey number of the Petersen graph \cite{R}.

In this paper, we increase the lower bound and prove $R(P) \geq 22$. 
We do this by exhibiting a self-complementary graph of order 21 and prove that it does not contain a subgraph isomorphic to the Petersen graph.
The graph in question is due to Sachs and is one member of the family of graphs he constructed as examples of regular self-complementary graphs of order $4k+1$ \cite{S}.
The graph of order $4k+1$ is constructed as follows.
We label the vertices $1,2, \dots, 4k, 4k+1$.
Distinct vertices $i$ and $j$ in the interval $[1,4k]$ are connected by an edge if and only if $i+j \equiv 0,1 \imod 4$.
Then vertex $4k+1$ is connected to all even numbered vertices in $[1,4k]$.
We now state our main results.

\begin{theorem}\label{thm_Main}
The Sachs graph of order 21 does not contain a subgraph isomorphic to the Petersen graph.
\end{theorem}

\noindent
As the Sachs graph is self-complementary \cite{S}, the following corollary is immediate.
\begin{cor} For the Petersen graph $P$,
$$R(P) \geq 22.$$
\end{cor}


\section{Proof of Theorem \ref{thm_Main} }\label{sec_Proof}
For a graph $G$, we denote its vertex set by $V(G)$.
We will use the facts that the Petersen graph is symmetric, i.e., both vertex and edge transitive \cite{CW}, and has a diameter of two \cite{HS}.

\begin{proof}
Let $C = \{1, \dots, 20\}$. Recall, the Sachs graph of order 21 has vertex set $C \cup \{21\}$ and edge set 
$$\{(i,j) \mid i,j \in C; i \neq j; i+j \equiv 0,1 \imod{4}\} \cup \{(i,21) \mid i \in C; i \equiv 0 \imod 2\}.$$ 
We partition $C$ into four disjoint subsets $C_0, C_1, C_2, C_3$, corresponding to the intersection of $C$ with the congruence classes modulo four, i.e.,
$C_0 := \{4, 8, \dots, 20\}$,
$C_1 := \{1, 5, \dots, 17\}$,
$C_2 := \{2, 6, \dots, 18\}$ and
$C_3 := \{3, 7, \dots, 19\}$.
We note that edges between vertices in $C$ are completely determined by their congruence class. For example, all vertices in $C_0$ are connected to all other vertices in $C_0$ and to all vertices in $C_1$, but not to any vertices in $C_2$ nor $C_3$.

Assume, for the sake of contradiction that our Sachs graph does contain a subgraph isomorphic to the Petersen graph, $P$. 
We label the vertices of $P$ as $v_1, v_2, \dots, v_{10}$ as shown in Figure \ref{fig:petersen_graph_Kempe}.
(The diagrammatical representation of the Petersen graph in Figure \ref{fig:petersen_graph_Kempe} is due to Kempe \cite{K}.)
We analyze $P$ in two cases, according to whether vertex $21$ of the Sachs graph is in $V(P)$ or not.

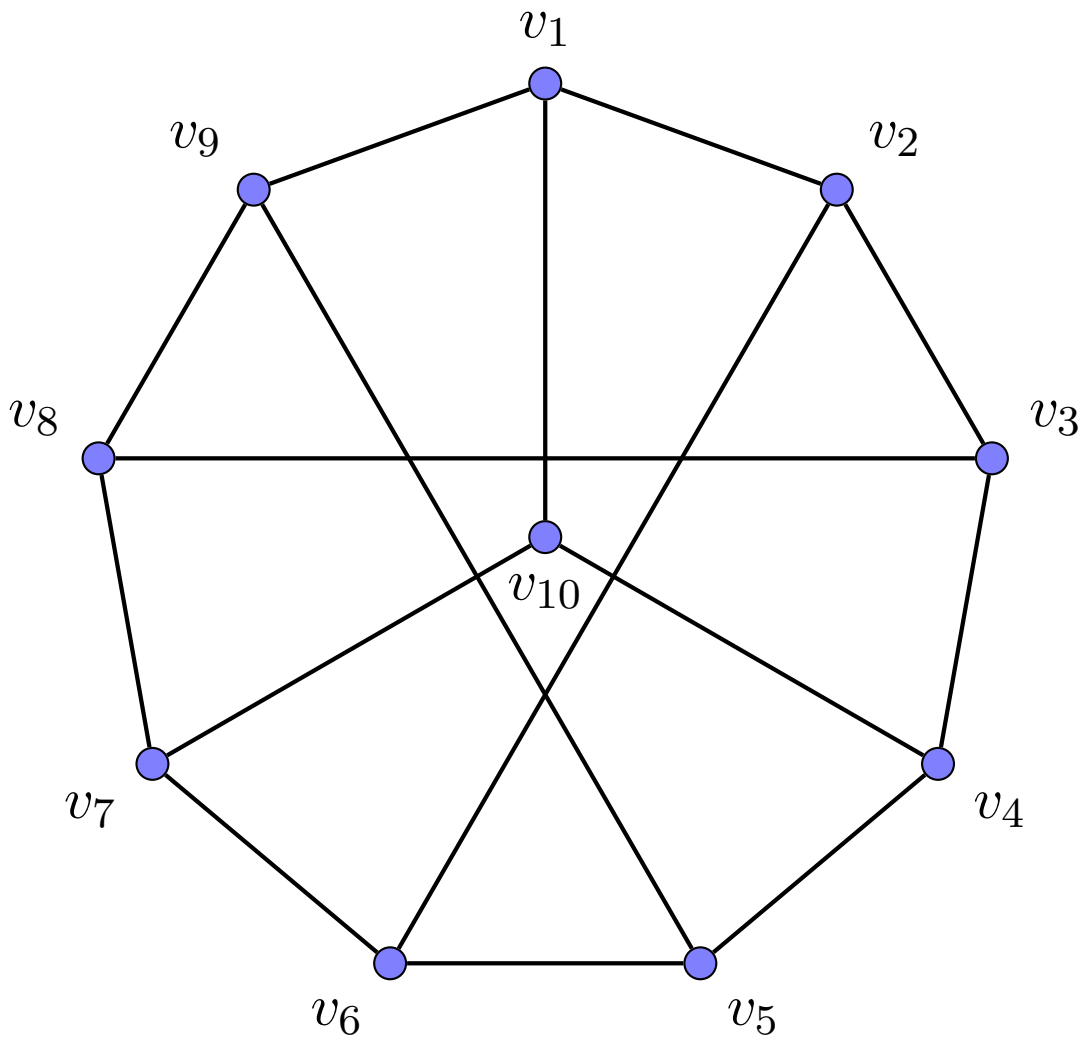
\begin{figure}[htbp]
    \centering
    \begin{tikzpicture}[
    vertex/.style={circle, draw=black, fill=blue!50, inner sep=0pt, minimum size=6pt},
    edge/.style={thick, black}
]

    
    \node[vertex, label=below:{$v_{10}$}] (V10) at (0,0) {};
    
    \foreach \i/\ang in {1/90, 2/50, 3/10, 4/330, 5/290, 6/250, 7/210, 8/170, 9/130} {
        \node[vertex, label={\ang:{$v_{\i}$}}] (V\i) at (\ang:3.0) {};
    }

    
    \draw[edge] (V1) -- (V2) -- (V3) -- (V4) -- (V5) -- (V6) -- (V7) -- (V8) -- (V9) -- (V1);
    
    \draw[edge] (V1) -- (V10);
    \draw[edge] (V4) -- (V10);
    \draw[edge] (V7) -- (V10);
    
    \draw[edge] (V3) -- (V8);
    \draw[edge] (V2) -- (V6);
    \draw[edge] (V9) -- (V5);


\end{tikzpicture}
\caption{Kempe Representation of the Petersen Graph}
    \label{fig:petersen_graph_Kempe}
\end{figure}

\underline{Case 1: $21 \notin V(P)$}.
Therefore $V(P) \subset C$.\\
(a) We first prove that $P$ cannot contain any vertices from $C_0$.
Assume, for the sake of contradiction, that $V(P)$ contains a vertex from $C_0$. As $P$ is vertex transitive we can assume without loss of generality that $v_1 \in C_0$. 
This implies that the neighbors of $v_1$ must be elements of $C_0$ or $C_1$,  i.e., $v_2, v_9, v_{10} \in C_0 \cup C_1$.
Furthermore, as the diameter of $P$ is two, all other vertices must be in $C_0, C_1$ or $C_3$, i.e., $v_3, v_4, \dots, v_8 \in C_0 \cup C_1 \cup C_3$. 
So, we see that it is not possible for $P$ to contain any vertices from $C_2$ if it contains a vertex from $C_0$.

If, in addition, we assume that $v_2 \in C_1$, then we must have $v_3, v_6 \in  C_0 \cup C_3$ and $v_4, v_5, v_7, v_8, v_9, v_{10} \in C_0 \cup C_1$.
If $v_3 \in C_3$, then this forces $v_4, v_8 \in C_1$ and $v_5, v_6, v_7, v_9, v_{10} \in C_0$. 
This means we get six vertices of $P$ in total in $C_0$ which cannot happen as $C_0$ only has five elements.
So $v_3 \in C_0$.
Similarly, if $v_6 \in C_3$, then this forces $v_5, v_7 \in C_1$ and $v_4, v_8, v_9, v_{10} \in C_0$.  
Again, this means we get six vertices of $P$ in total in $C_0$ which cannot happen.
So $v_6 \in C_0$.
So, we have shown that if $v_1 \in C_0$ and $v_2 \in C_1$, then $v_3, v_6 \in C_0$ and $v_4, v_5, v_7, v_8, v_9, v_{10} \in C_0 \cup C_1$.

Now, if $v_4 \in C_1$, then $v_5, v_{10} \in C_0$. 
Thus, we have five vertices ($v_1,v_3, v_5, v_6, v_{10}$) in $C_0$ so the remaining five must be in $C_1$.
But this implies that $v_8, v_9 \in C_1$ which is a contradiction as they are neighbors.  
So $v_4 \in C_0$.
Similarly, if $v_5 \in C_1$, then $v_{9} \in C_0$.
Thus, we have five vertices ($v_1,v_3, v_4, v_6, v_{9}$) in $C_0$ so the remaining five must be in $C_1$.
But this implies that $v_7, v_8 \in C_1$ which is a contradiction as they are neighbors.  
So $v_5 \in C_0$.
We now have five vertices ($v_1, v_3, v_4, v_5, v_6$) in $C_0$ so the remaining five must be in $C_1$.
Again, this leads to a contradiction as $v_7$ and $v_8$, for example, are neighbors so can't both be in $C_1$.
So, overall, it's not possible to have $v_2 \in C_1$ when $v_1 \in C_0$.
Therefore, as $P$ is symmetric, we have now proven that if $P$ contains a vertex from $C_0$ then that vertex can't have a neighbor from $C_1$.

We now consider the possibility that $v_1$ and $v_2$ are both in $C_0$. Based on the previous conclusion, none of the neighbors of $v_1$ and $v_2$, which are both in $C_0$, can be in $C_1$, so they must all be in $C_0$, i.e., $v_3, v_6, v_9, v_{10} \in C_0$. But this means we have six vertices in $C_0$ which cannot happen. So, it's not possible to have $v_2 \in C_0$ when $v_1 \in C_0$. 
As $P$ is symmetric and the only two possibilities for a neighbor of a vertex in $C_0$ is a vertex from $C_0$ or from $C_1$, we have now ruled out the possibility that $P$ contains a vertex from $C_0$. 

(b) We can repeat the argument in (a) to show that $P$ does not contain any vertices from $C_2$. We start by assuming $v_1 \in C_2$ and follow the same steps as above but with $C_0$ replaced by $C_2$, and, $C_1$ replaced by $C_3$ (and vice versa).

(c) Having ruled out $P$ containing vertices from $C_0$ or $C_2$, we now assume $v_1 \in C_1$. Thus, the neighbors of $v_1$, i.e., $v_2, v_9$ and $v_{10}$, must all be in $C_3$ and those vertices a distance of two from $v_1$, which are $v_3, v_4, \dots, v_8$, have no choice but to be in $C_1$. Thus, we get a total of seven vertices in $C_1$ which cannot happen. So it's not possible for $v_1$, or any other vertex of $P$ by vertex transitivity, to be in $C_1$. So all vertices of $P$ must be elements of $C_3$ which is also a contradiction. Therefore, we can conclude $21 \notin V(P)$ is not possible.

\underline{Case 2: $21 \in V(P)$}. 
As $P$ is vertex transitive, we can assume, without loss of generality, that $v_{10} = 21$.
This means that the neighbors of $v_{10}$, i.e., $v_1, v_4$ and $v_7$, must be even, i.e., elements of $C_0 \cup C_2$.
We will now show that $v_1, v_4$ and $v_7$ are either all in $C_0$ or all in $C_2$.

(i) Assume, for the sake of contradiction, that exactly two of $v_1, v_4$ and $v_7$ are in $C_0$.
Consider the permutation $\sigma =(1,4,7)(2,5,8)(3,6,9) \in S_{10}$.
It is easy to see that $v_i \to v_{\sigma{(i)}}$ is an automorphism on $P$.
So, without loss of generality, we can assume $v_1, v_4 \in C_0$ and $v_7 \in C_2$.
This implies $v_2, v_3, v_5, v_9 \in C_0 \cup C_1$ and $v_6, v_8 \in C_2 \cup C_3$.
Now, $v_5$ and $v_6$ are neighbors, so the only possibility is that $v_5 \in C_1$ and $ v_6 \in C_3$.
Similarly, as $v_8$ and $v_9$ are neighbors, we must have $v_8 \in C_3$ and $v_9 \in C_1$.
But now we have $v_5$ and $v_9$, which are neighbors, both in $C_1$, which can't happen.
So, it is not possible for exactly two of $v_1, v_4$ and $v_7$ to be in $C_0$.

(ii) A similar argument to (i), but with $C_0$ replaced by $C_2$, and, $C_1$ replaced by $C_3$ (and vice versa), rules out exactly two of $v_1, v_4$ and $v_7$ being in $C_2$.
So, $v_1, v_4$ and $v_7$ are either all in $C_0$ or all in $C_2$.

(iii) Let's assume $v_1, v_4, v_7 \in C_0$.
This implies $v_2, v_3, v_5, v_6, v_8, v_9 \in C_0 \cup C_1$.
If $v_2 \in C_1$ then $v_3, v_6 \in C_0$.
So we now have five vertices in $C_0$, i.e., $v_1, v_3, v_4, v_6, v_7$, forcing the remaining vertices $v_5, v_8$ and  $v_9$ to be in $C_1$.
This is a contradiction as neighbors can't both be in $C_1$.
So $v_2 \in C_0$.
Now, if $v_5 \in C_1$ then $v_6, v_9 \in C_0$ and so we get six vertices in $C_0$, i.e., $v_1, v_2, v_4, v_6, v_7$ and $v_9$, which is a contradiction as $C_0$ only has five elements.
So, $v_5 \in C_0$.
Thus, we have now shown that $v_1, v_2, v_4, v_5,$ and $v_7$, are all in $C_0$, which only contains five elements, so the remaining vertices $v_3, v_6, v_8$ and $v_9$ must be in $C_1$. 
Again we have the contradiction of adjacent vertices both being in $C_1$.
So it's not possible to have $v_1, v_4$ and $v_7$ all in $C_0$.

(iv) A similar argument to (iii), but with $C_0$ replaced by $C_2$, and, $C_1$ replaced by $C_3$ (and vice versa), rules out $v_1, v_4$ and $v_7$ all being in $C_2$.

This allows us to conclude that $21 \in V(P)$ is not possible.
So no subgraph $P$ exists.
\end{proof}


\vspace{6pt}

\section*{Funding}
The author is supported by a grant from the Simons Foundation.


\vspace{6pt}

\section*{Conflicts of Interest}
The author has no relevant financial or non-financial interests to disclose.


\end{document}